\documentclass[a4paper,10pt]{amsart}
\usepackage{amsthm,amsmath,amssymb,hyperref,mathrsfs}
\usepackage{mathtools}

\title{Extremal Cover-Free Families as Block Designs}
\author{Christopher Chin}
\address{California State University, Chico}
\email{cchin11@csuchico.edu}


\newtheorem{theorem}{Theorem}[section]

\newtheorem{corollary}[theorem]{Corollary}
\newtheorem{lemma}[theorem]{Lemma}

\theoremstyle{definition}
\newtheorem{definition}[theorem]{Definition}
\newtheorem{notation}[theorem]{Notation}

\newcommand{\cT}{\mathcal{T}}
\newcommand{\cP}{\mathcal{P}}
\newcommand{\cC}{\mathcal{C}}
\DeclarePairedDelimiter{\abs}{\lvert}{\rvert}

\begin{document}

\begin{abstract}
    Let $2 \leq t<k<n$ and suppose that $r=(k-1)/(t-1)$ is an integer. A $k$-uniform family $\cT \subseteq \binom{[n]}{k}$ is $r$-cover-free if no block in $\cT$ is contained in the union of at most $r$ others. Erdős, Frankl, and Füredi proved that, for sufficiently large $n$, 
    \[
    \abs \cT \leq \binom{n}{t}/\binom{k}{t}
    \]
    with equality if and only if $\cT$ is a Steiner $S(t,k,n)$ system. We give an elementary proof that the same conclusion holds under the explicit condition
    \[
    n > k + \frac{(k-t+1)(k-t)}{t-1}.
    \]
    Fisher's inequality, applied to a derived 2-design, shows that this condition is satisfied whenever a nontrivial $S(t,k,n)$ exists. Consequently, \emph{every} nontrivial Steiner system with $k \equiv 1 \pmod{t-1}$ is a maximum-size $k$-uniform $r$-cover-free family, with no additional largeness assumption on $n$.
    
    We also introduce a weaker multiplicity-analogue of cover-freeness which is satisfied by $t$-$(n,k,\lambda)$ designs. Under the same numerical conditions on $n,k,r$, and $t$, every $(r, \lambda)$-public-cover-free family $\cT \subseteq \binom{[n]}{k}$ satisfies
    \[
    \abs \cT \leq \lambda\binom{n}{t}/\binom{k}{t}
    \]
    with equality if and only if $\cT$ is a $t$-$(n,k,\lambda)$ design.
\end{abstract}

\maketitle

\section{Introduction}

Throughout, denote by $[n]$ the set $\{1, \dots, n\}$, and denote by $\binom{X}{s}$ the collection of all $s$-subsets of a set $X$. A subcollection $\cT \subseteq \binom{[n]}{k}$ is called a \textbf{$k$-uniform family} (of sets, on $n$ points), and its members are called \textbf{blocks}. We say a block $A \in \cT$ is \textbf{covered} by $r$ other blocks if $A$ is a subset of the union of $r$ other blocks. The family $\cT$ is \textbf{$r$-cover-free} if none of its blocks are covered by at most $r$ others. (When $\abs \cT \geq r+1$, this is equivalent to the usual definition in which \emph{exactly} $r$ other blocks cover another.)

Cover-free families were introduced in the study of superimposed codes and nonadaptive group testing, where they are equivalently represented by disjunct binary matrices; they have since become classical objects in extremal set theory. We refer to \cite{Wei2006} for a survey of their constructions, applications, equivalent formulations, and generalizations.

There is a natural connection between uniform cover-free families and block designs. We say that a block $B$ \textbf{owns} a set $S$ if $S \subseteq B$. A \textbf{$t$-packing} is a family $\cT \subseteq \binom{[n]}{k}$ in which every $t$-subset is owned by at most one block. A \textbf{Steiner $S(t,k,n)$ system} is a $t$-packing where every $t$-subset is owned by exactly one block. More generally, a \textbf{$t$-$(n,k,\lambda)$ design} is a $k$-uniform family $\cT \subseteq \binom{[n]}{k}$ in which every $t$-subset is owned by \emph{exactly} $\lambda$ blocks; thus a Steiner $S(t,k,n)$ system is precisely a $t$-$(n,k,1)$ design. Keevash proved in \cite{Keevash2026} that, for fixed $t,k,\lambda$, a $t$-$(n,k,\lambda)$ design exists for every sufficiently large $n$ satisfying the necessary divisibility conditions.

Distinct blocks in a $t$-packing intersect in at most $t-1$ points. Consequently, if $k=r(t-1)+1$, then for a block $A$ in a $t$-packing $\cT$, any $r$ blocks distinct from $A$ cover at most $r(t-1)=k-1$ points of $A$. Thus every such $t$-packing is $r$-cover-free. Since each block owns $\binom{k}{t}$ of the $\binom{n}{t}$ total $t$-subsets of $[n]$, the upper bound for the size of a $t$-packing is
\[
\abs \cT \leq \binom{n}{t}/\binom{k}{t}
\]
with equality if and only if $\cT$ is a Steiner system $S(t,k,n)$. (Analogous reasoning gives that a $t$-$(n,k,\lambda)$ design has block count $\abs\cT = \lambda\binom{n}{t}/\binom{k}{t}$.)

An arbitrary $r$-cover-free family is not necessarily a $t$-packing, so it is not immediate that the packing bound holds for $r$-cover-free families. Erdős, Frankl, and Füredi proved in \cite{EFF1985} that this packing bound holds when $n$ is sufficiently large:

\begin{theorem}[Erdős-Frankl-Füredi]
    Let $k=r(t-1)+1$, and let $\cT \subseteq \binom{[n]}{k}$ be an $r$-cover-free family. For $n$ large enough with respect to $k$,
    \[
    \abs\cT \leq \binom{n}{t}/\binom{k}{t},
    \] 
    with equality if and only if $\cT$ is an $S(t,k,n)$.
\end{theorem}

Their theorem is stated without an explicit threshold for $n$, although the case $r=2$ had been previously established without a large-$n$ assumption, again by Erdős-Frankl-Füredi in \cite{EFF1982}.

Our main result gives an explicit sufficient condition for any set of parameters satisfying $k=r(t-1)+1$:

\begin{theorem} \label{thm:cover-free-result}
    Let $2 \leq t < k < n$, and suppose that $k=r(t-1)+1$. If $\cT \subseteq \binom{[n]}{k}$ is an $r$-cover-free family, and 
    \[
    n > k + \frac{(k-t+1)(k-t)}{t-1},
    \]
    then 
    \[
    \abs\cT \leq \binom{n}{t}/\binom{k}{t},
    \]
    with equality if and only if $\cT$ is an $S(t,k,n)$.
\end{theorem}

The significance of this threshold is that it is automatically satisfied whenever an $S(t,k,n)$ exists. Indeed, fixing a $(t-2)$-subset of an $S(t,k,n)$ produces a derived $S(2,k-t+2,n-t+2)$. Fisher's inequality applied to this derived design gives
\[
n \geq k+(k-t+1)^2 > k+\frac{(k-t+1)(k-t)}{t-1}.
\]
Thus Theorem \ref{thm:cover-free-result} has the following consequence.

\begin{corollary} \label{cor:steiner-systems}
    Let $2 \leq t < k < n$. Suppose that 
    \[
    r = \frac{k-1}{t-1}
    \]
    is an integer, and suppose that an $S(t,k,n)$ exists. Then the maximum-size $k$-uniform $r$-cover-free families on $n$ points are precisely the Steiner $S(t,k,n)$ systems.
\end{corollary}

The proof of Theorem \ref{thm:cover-free-result} is elementary and compares the number of unowned $t$-subsets with the excess incidence count of $t$-subsets.

We also consider the analogous problem for $t$-$(n,k,\lambda)$ designs, and prove a multiplicity extension of Theorem \ref{thm:cover-free-result}. The most direct multiplicity version of cover-freeness is too restrictive: even genuine $t$-$(n,k,\lambda)$ designs might not satisfy it. We therefore introduce a weaker condition adapted to block designs, which we call $(r, \lambda)$-public-cover-freeness. Under the same conditions on the parameters as in Theorem \ref{thm:cover-free-result}, we prove that every $(r,\lambda)$-public-cover-free family $\cT\subseteq\binom{[n]}{k}$ satisfies
\[
\abs \cT \leq \lambda\binom{n}{t}/\binom{k}{t}
\]
with equality if and only if $\cT$ is a $t$-$(n,k,\lambda)$ design; see Theorem \ref{thm:public-cover-free-result}.

\section{Extremal Bound for Cover-Free Families}

The backward implication of the if and only if statement in Theorem \ref{thm:cover-free-result} is well known and not difficult to derive: if $\cT$ is an $S(t,k,n)$, no two blocks may overlap in $t$ or more points. Thus, for any block $A \in \cT$, any choice of at most $r$ other blocks may cover at most $r(t-1)=k-1$ points of $A$, so $\cT$ is $r$-cover-free. Furthermore, it has the specified block count $\abs\cT=\binom{n}{t}/\binom{k}{t}$.

It remains to prove the upper bound and characterize equality. 

\begin{lemma}\label{lem:partition-blocking-minimum}
    Let $Z$ be a set containing $mq$ elements, and let $\cP \subseteq \binom{Z}{q}$. Also denote by
    \[
    \Pi = \left\{\pi \subseteq \binom{Z}{q} : \pi \text{ partitions } Z\right\}
    \]
    the set of all partitions of $Z$ into $m$ parts of size $q$. If every $\pi \in \Pi$ has nonempty intersection with $\cP$, then 
    \[
    \abs\cP \geq \binom{mq-1}{q-1}.
    \]
\end{lemma}
\begin{proof}
    Each $q$-subset of $Z$ is contained in the same number (say, $c$) of partitions in $\Pi$ by symmetry. We can count pairs $(P, \pi) \in \cP \times \Pi$ where $P \in \pi$ in two ways; we can either choose one of the elements of $\cP$ first, which will be a member of $c$ partitions, or we can choose one of the $\abs\Pi$ partitions first, and there must be at least one member of $\cP$ in that partition, so
    \[
    \abs\cP c \geq \abs \Pi \quad\implies\quad \abs\cP \geq \abs \Pi/c.
    \]
    
    We can also count pairs $(P, \pi)$ where $\pi \in \Pi$, $P \in \pi$ (but this time we do not require $P \in \cP$). We can either choose one of the $\abs \Pi$ partitions first and pick one of its $m$ subsets, or we can first choose one of the $\binom{mq}{q}$ possible $q$-subsets and then one of the $c$ partitions containing it:
    \[
    \abs \Pi m = \binom{mq}{q}c \quad\implies\quad \abs \Pi/c = \binom{mq}{q}/m = \binom{mq-1}{q-1}.
    \]
    
    Combining these, we have that
    \[
    \abs\cP \geq  \binom{mq-1}{q-1}.
    \]
    as desired.
\end{proof}

\begin{notation}
    Let $\cT \subseteq \binom{[n]}{k}$. For a subset $S \subseteq [n]$, denote by
    \[
    d(S) = \#\{B \in \cT : S \subseteq B\}
    \]
    the number of blocks containing $S$. 
\end{notation}

Additionally, we say $S$ is \emph{unowned} if $d(S)=0$, we say $S$ is \emph{private} if $d(S)=1$, and we say $S$ is \emph{public} if $d(S) \geq 2$.

\begin{lemma} \label{lem:private-propagation}
    Suppose $\cT \subseteq \binom{[n]}{k}$ is $r$-cover-free, with $k=r(t-1)+1$. Also suppose some $A \in \cT$ has some $X \in \binom{A}{t}$ which is public; that is, $d(X) \geq 2$. Let $A \setminus X$ be partitioned into $r-1$ parts, each of size $t-1$:
    \[
    A \setminus X = \bigsqcup_{i=1}^{r-1}P_i, \qquad \abs{P_i} = t-1.
    \]
    For every such partition, some $P_i$ is private.
\end{lemma}
\begin{proof}
    Observe that $\abs{A \setminus X} = k-t = r(t-1)+1 - t = (r-1)(t-1)$, so $A \setminus X$ is of the right size to be partitioned in this way.

    Suppose for the sake of contradiction that some partition $A \setminus X = \bigsqcup_{i=1}^{r-1}P_i$ existed with each $\abs{P_i}=t-1$ where each $P_i$ is not private. Clearly $d(P_i) \neq 0$ as $P_i \subseteq A \in \cT$, so each $P_i$ is in fact public.

    For each $P_i$, let $B_i \in \cT \setminus \{A\}$ be some other block owning $P_i$ (which exists, as $P_i$ is public) and let $B_X \in \cT \setminus \{A\}$ be some other block owning $X$. But then
    \[
    A \subseteq B_X \cup \bigcup_{i=1}^{r-1}B_i.
    \]
    Some of the blocks may be repeated in the union, but in any case $A$ is covered by at most $r$ other blocks, contradicting $r$-cover-freeness.
\end{proof}

Now we can finally state the proof of Theorem \ref{thm:cover-free-result}. 

\begin{proof}[Proof of Theorem \ref{thm:cover-free-result}]
    Let $\cT \subseteq \binom{[n]}{k}$ be $r$-cover-free, and let $k=r(t-1)+1$.
    
    Some $t$-subsets $S \in \binom{[n]}{t}$ may be unowned, and some may be owned more than once. Denote by $U$ the number of unowned $t$-subsets, and $E$ the number of times $t$-subsets are owned more than once. More explicitly, let
    \[
    U = \#\left\{S \in \binom{[n]}{t} : d(S) = 0\right\}, \qquad E = \sum_{S \in \binom{[n]}{t}}\max(d(S)-1, 0).
    \]
    Since each block $B \in \cT$ owns $\binom{k}{t}$ different $t$-subsets, 
    \[
    \binom{k}{t}\abs\cT = \sum_{S \in \binom{[n]}{t}}d(S)=\binom{n}{t}-U+E
    \]
    because there are $\binom{n}{t}$ $t$-subsets in total, $U$ of them are unowned, and blocks excessively own $t$-subsets $E$ times. Of course, if $E=U=0$, then $\cT$ is a Steiner $S(t,k,n)$ system.

    Also denote by $p$ the number of private $(t-1)$-subsets, and $R$ the number of times public $t$-subsets are owned: 
    \begin{align*}
    p &= \#\left\{e \in \binom{[n]}{t-1} : d(e)=1\right\}, \\ 
    R &= \#\left\{(A,X) : A \in \cT, X \in \binom{A}{t}, d(X) \geq 2\right\} = \sum_{\underset{d(S)\geq2}{S \in \binom{[n]}{t}}} d(S).
    \end{align*}
    Note $E \leq R$.

    Fix a pair $(A, X)$ where $A \in \cT$ and $X \in \binom{A}{t}$ is public; there are $R$ such pairs. Denote by
    \[
    \cP_{A\setminus X} = \left\{e \in \binom{A \setminus X}{t-1} : d(e)=1\right\}
    \]
    the set of all private $(t-1)$-subsets in $A \setminus X$. By Lemma \ref{lem:private-propagation}, every partition of $A \setminus X$ into $r-1$ parts of size $t-1$ has some private $(t-1)$-subset. In other words, every such partition has nonempty intersection with $\cP_{A \setminus X}$. In particular, by Lemma \ref{lem:partition-blocking-minimum},  
    \[
    \abs{\cP_{A\setminus X}} \geq \binom{k-t-1}{t-2}.
    \]

    Now count triples $(A, X, e)$ where $A$ is a block, $X$ is a public $t$-subset of $A$, and $e$ is a private $(t-1)$-subset disjoint from $X$. There are $R$ pairs $(A, X)$, and for each such pair we can choose at least $\binom{k-t-1}{t-2}$ private $(t-1)$-subsets $e$ in $A \setminus X$. On the other hand, if we first choose a private $e \in \binom{[n]}{t-1}$ (of which there are $p$), there is one block $A \in \cT$ containing it and $\binom{k-t+1}{t}$ ways to choose a $t$-subset $X \subseteq A \setminus e$. Each such $X$ is not necessarily public, but we get an inequality:
    \[
    R\binom{k-t-1}{t-2} \leq p\binom{k-t+1}{t}.
    \]
    But then
    \[
    E \leq R \leq p\binom{k-t+1}{t} / \binom{k-t-1}{t-2} = \frac{p(k-t+1)(k-t)}{t(t-1)}.
    \]

    We can also bound $U$: count pairs $(Y, e)$ where $Y \in \binom{[n]}{t}$ is unowned and $e$ is a private $(t-1)$-subset of $Y$. There are $p$ ways to choose a private $(t-1)$-subset $e$, and if we choose $y \in [n] \setminus A$, where $A$ is the unique block containing $e$, then $Y = e \cup \{y\}$ must be unowned. On the other hand, if we choose an unowned $Y \in \binom{[n]}{t}$ (of which there are $U$), there are $t$ choices of $e \in \binom{Y}{t-1}$; each such $e$ may not necessarily be private, but we get an inequality:
    \[
        p(n-k) \leq Ut \quad\implies\quad U \geq \frac{p(n-k)}{t}.
    \]

    Finally we combine the bounds for $U$ and $E$:
    \begin{align*}
        \binom{k}{t}\abs\cT &= \binom{n}{t}-U+E \\
        &\leq \binom{n}{t} - \frac{p(n-k)}{t} + \frac{p(k-t+1)(k-t)}{t(t-1)} \\
        &= \binom{n}{t} - \frac{p}{t}\left(n-k-\frac{(k-t+1)(k-t)}{t-1}\right).
    \end{align*}

    In particular, for $n > k + \frac{(k-t+1)(k-t)}{t-1}$, 
    \[
    \abs\cT \leq \binom{n}{t} / \binom{k}{t}
    \]
    with equality implying $p=0$. 
    
    Now $p=0$ implies $E=0$ by the upper bound, and $\abs\cT = \binom{n}{t}/\binom{k}{t}$ implies further that $E=U=0$. In other words, every $t$-subset in $\binom{[n]}{t}$ is owned by exactly one block, and we conclude that $\cT$ forms an $S(t,k,n)$. 
\end{proof}

\begin{proof}[Proof of Corollary \ref{cor:steiner-systems}]
    Let $\cT$ be a nontrivial $S(t,k,n)$, meaning $2 \leq t < k < n$. Fix any $(t-2)$-subset $X \in \binom{[n]}{t-2}$; we construct a \emph{derived design} of $\cT$ by 
    \[
    \cT|_X = \{B \setminus X : B \in \cT, X \subseteq B\}.
    \]
    It is well known that this will form a nontrivial Steiner $S(2, k-t+2,n-t+2)$ system.
    
    Now Fisher's inequality \cite{Stinson2004} states that for a nontrivial 2-design, the number of blocks is at least the number of points. For an $S(2, k', n')$, this means that
    \[
    \binom{n'}{2}/\binom{k'}{2} = \frac{n'(n'-1)}{k'(k'-1)} \geq n' \quad\implies\quad n' \geq {k'}^2-k'+1
    \]
    
    Applying this inequality to $\cT|_X$, we obtain
    \[
    n-t+2 \geq (k-t+2)^2-(k-t+2)+1.
    \]
    But then
    \[
    n \geq k+(k-t+1)^2 > k+\frac{(k-t+1)(k-t)}{t-1}.
    \]
    
    Thus the restriction on $n$ in Theorem \ref{thm:cover-free-result} is satisfied. The theorem shows that every $k$-uniform $r$-cover-free family on $n$ points has at most $\binom{n}{t}/\binom{k}{t}$ blocks, with equality precisely for Steiner $S(t,k,n)$ systems. Since $\cT$ attains this bound, these are exactly the maximum-size families.
\end{proof}

\section{Multiplicity Extension}

To extend the preceding argument to $t$-$(n,k,\lambda)$ designs, we need a multiplicity analogue of cover-freeness. A natural first candidate is the following.
\begin{definition}
    Suppose $\cT \subseteq \binom{[n]}{k}$. We say that $\cT$ is \textbf{$(r,\lambda)$-multicover-free} if, for any block $A \in \cT$ and any collection of other blocks $\cC \subseteq \cT \setminus \{A\}$ of blocks where $\abs\cC \leq r\lambda$, not all points $x \in A$ are covered by $\lambda$ or more blocks in $\cC$. That is, there is some $x \in A$ such that $\#\{B \in \cC:x \in B\} \leq \lambda-1$.
\end{definition}

Indeed, if we take $\lambda=1$ we recover ordinary $r$-cover-freeness. However, for larger $\lambda$, this condition is too strong for the design problem. To illustrate this, consider any $2$-$(n,3,2)$ design. Set $r=\frac{k-1}{t-1}=2$, so we might expect this to be $(2,2)$-multicover-free. But for any block $A = \{a,b,c\}$, there are other blocks $B_{ab},B_{bc},B_{ac} \neq A$ containing $\{a,b\}, \{b,c\}, \{a,c\}$ respectively. These three blocks are distinct, and every point in $A$ lies in two of them, so the design is not $(2,2)$-multicover-free.

But there is still a useful sense in which we can generalize cover-freeness. This informs the following definitions:

\begin{definition}
    Suppose $\cT \subseteq \binom{[n]}{k}$, and let $S \subseteq [n]$. If $1 \leq d(S) \leq \lambda$, we say $S$ is \textbf{$\lambda$-private}. If $d(S) \geq \lambda+1$, we say $S$ is \textbf{$\lambda$-public}.
\end{definition}

\begin{definition}
    Suppose $\cT \subseteq \binom{[n]}{k}$. We say that $\cT$ is \textbf{$(r,\lambda)$-public-cover-free} if, for any block $A \in \cT$, every partition
    \[
    A = \bigsqcup_{i=1}^\ell P_i, \qquad \ell \leq r
    \]
    has a part $P_i$ satisfying $d(P_i) \leq \lambda$. 

    In other words, $\cT$ is $(r,\lambda)$-public-cover-free if there is no way to partition any block $A \in \cT$ into at most $r$ parts where each part is $\lambda$-public.
\end{definition}

This definition retains the necessary features; note that $(r,1)$-public-cover-freeness is still equivalent to ordinary $r$-cover-freeness. Note that this is a strictly weaker condition; $(r,\lambda)$-multicover-freeness implies $(r,\lambda)$-public-cover-freeness. Indeed, a partition of $A$ into at most $r$ different $\lambda$-public parts would allow us to choose $\lambda$ blocks other than $A$ containing each part, producing at most $r\lambda$ blocks that cover every point of $A$ at least $\lambda$ times. 

The advantage of public-cover-freeness is that every $t$-$(n,k,\lambda)$ design is $(r,\lambda)$-public-cover-free whenever $r\leq\frac{k-1}{t-1}$. To see this, a partition of a $k$-set into at most $r$ parts has a part of size at least $t$. That part contains a $t$-subset which is owned exactly $\lambda$ times, and therefore the part itself is owned at most $\lambda$ times. It is for these reasons that we use public-cover-freeness as a condition for the following theorem.

\begin{theorem} \label{thm:public-cover-free-result}
    Suppose $\cT \subseteq \binom{[n]}{k}$, $k=r(t-1)+1$, and $\cT$ is $(r,\lambda)$-public-cover-free (and $2 \leq t<k<n$). For $n > k+\frac{(k-t+1)(k-t)}{t-1}$, 
    \[
    \abs\cT \leq \lambda\binom{n}{t}/\binom{k}{t}
    \]
    with equality if and only if $\cT$ is a $t$-$(n,k,\lambda)$ design.
\end{theorem}

We have already shown the backward implication; indeed, a $t$-$(n,k,\lambda)$ design has the specified block count. The upper bound and forward implication remain to be proven.

\begin{lemma} \label{lem:lambda-private-propagation}
    Suppose $\cT \subseteq \binom{[n]}{k}$ is $(r, \lambda)$-public-cover-free, with $k=r(t-1)+1$. Also suppose some $A \in \cT$ has some $X \in \binom{A}{t}$ which is $\lambda$-public; that is, $d(X) \geq \lambda+1$. Let $A \setminus X$ be partitioned into $r-1$ parts of size $t-1$:
    \[
    A \setminus X = \bigsqcup_{i=1}^{r-1}P_i, \qquad \abs{P_i} = t-1.
    \]
    For each such partition, some $P_i$ is $\lambda$-private.
\end{lemma}

This is the $\lambda$-analogue of Lemma \ref{lem:private-propagation}.

\begin{proof}
    Observe that $\abs{A \setminus X} = k-t = r(t-1)+1 - t = (r-1)(t-1)$, so $A \setminus X$ is of the right size to be partitioned in this way.

    Suppose for the sake of contradiction that some partition $A \setminus X = \bigsqcup_{i=1}^{r-1}P_i$ existed with each $\abs{P_i} = t-1$ where each $P_i$ is not $\lambda$-private. Clearly $d(P_i) \neq 0$ as $P_i \subseteq A \in \cT$, so each $P_i$ is in fact $\lambda$-public.

    But then $\{X, P_1, P_2, \dots, P_{r-1}\}$ is a partition of $A$ into $r$ parts which are all $\lambda$-public, contradicting $(r, \lambda)$-public-cover-freeness.
\end{proof}

Now we can complete the proof of Theorem \ref{thm:public-cover-free-result}, which is highly analogous to the proof of Theorem \ref{thm:cover-free-result}.

\begin{proof}[Proof of Theorem \ref{thm:public-cover-free-result}]

    Some $t$-subsets are owned fewer than $\lambda$ times, and some are owned more than $\lambda$ times. We can write 
    \[
    \binom{k}{t}\abs\cT = \lambda\binom{n}{t} - U + E
    \]
    where
    \[
    U = \sum_{S \in \binom{[n]}{t}}\max(\lambda-d(S), 0), \qquad E = \sum_{S \in \binom{[n]}{t}}\max(d(S)-\lambda, 0).
    \]
    $U$ counts the number of missing $t$-subset incidences, and $E$ counts the number of excess $t$-subset incidences (where $t$-subsets are owned fewer than or more than $\lambda$ times, respectively). Note that if $E = U = 0$, then $\cT$ is a $t$-$(n,k,\lambda)$ design.

    Define $p$ to be the number of $\lambda$-private $(t-1)$-subsets, and $R$ to be the number of times $\lambda$-public $t$-subsets are owned. More explicitly, let
    \begin{align*}
        p &= \#\left\{e \in \binom{[n]}{t-1} : 1 \leq d(e) \leq \lambda\right\}, \\
        R &= \#\left\{(A,X) : A \in \cT, \; X \in \binom{A}{t}, \; d(X)\geq\lambda+1\right\} = \sum_{\underset{d(S) \geq \lambda+1}{S \in \binom{[n]}{t}}} d(S).
    \end{align*}
    Note $E \leq R$.

    First, fix a pair $(A,X)$ such that $A \in \cT$ and $X$ is a $\lambda$-public $t$-subset of $A$; there are $R$ such pairs. Denote by
    \[
    \cP_{A \setminus X} = \left\{e \in \binom{A \setminus X}{t-1} : 1 \leq d(e) \leq \lambda \right\}
    \]
    the set of all $\lambda$-private $(t-1)$-subsets in $A \setminus X$.

    For each partition $\pi$ of $A \setminus X$ into $r-1$ parts of size $t-1$, at least one part must be $\lambda$-private by Lemma \ref{lem:lambda-private-propagation}. Thus each such partition has nonempty intersection with $\cP_{A \setminus X}$. In particular, by Lemma \ref{lem:partition-blocking-minimum}, we have
    \[
    \abs{\cP_{A \setminus X}} \geq \binom{k-t-1}{t-2}.
    \]
    Thus there are at least $R\binom{k-t-1}{t-2}$ triples $(A,X,e)$ where $e \in \cP_{A \setminus X}$.

    On the other hand, if we first fix a $\lambda$-private $(t-1)$-subset $e \in \binom{[n]}{t-1}$, there are at most $\lambda$ ways to choose a block $A \supseteq e$ (because $d(e) \leq \lambda$) and $\binom{k-t+1}{t}$ ways to choose $X \in \binom{A \setminus e}{t}$, so 
    \[
    R \binom{k-t-1}{t-2} \leq p\lambda\binom{k-t+1}{t}.
    \]
    But then
    \[
    E \leq R \leq \frac{p\lambda(k-t+1)(k-t)}{t(t-1)}.
    \]

    Now instead fix a $\lambda$-private $e \in \binom{[n]}{t-1}$. Each block $B \supseteq e$ has $k-t+1$ possible $X \in \binom{B}{t}$ such that $X \supseteq e$ (by adding a point $x \in B \setminus e$ to $e$), so:
    \[
    \sum_{\underset{\abs X=t}{X \supseteq e}}d(X)=(k-t+1)d(e).
    \]
    But then
    \begin{align*}
        \sum_{\underset{\abs X=t}{X \supseteq e}}(\lambda-d(X)) &= \lambda(n-t+1)-(k-t+1)d(e) \\
        &\geq \lambda(n-t+1)-\lambda(k-t+1) = \lambda(n-k).
    \end{align*}
    Summing over all such $e$, each $t$-subset may be counted at most $t$ times (and note $d(X) \leq d(e) \leq \lambda$ when $e \subseteq X$, so $\lambda-d(X) \geq 0$), so 
    \[
        p\lambda(n-k) \leq \sum_{\underset{1 \leq d(e) \leq \lambda}{e \in \binom{[n]}{t-1}}} \sum_{\underset{\abs X=t}{X \supseteq e}}(\lambda-d(X)) \leq Ut
    \]
    and thus
    \[
    U \geq \frac{p\lambda(n-k)}{t}.
    \]

    Finally, we combine our bounds to get
    \begin{align*}
        \binom{k}{t}\abs\cT &= \lambda\binom{n}{t}-U+E \leq \lambda\binom{n}{t} - \frac{p\lambda(n-k)}{t} + \frac{p\lambda(k-t+1)(k-t)}{t(t-1)} \\
        &= \lambda\binom{n}{t}-\frac{p\lambda}{t}\left(n-k-\frac{(k-t+1)(k-t)}{t-1}\right).
    \end{align*}
    In particular, for $n>k+\frac{(k-t+1)(k-t)}{t-1}$, we have $\abs\cT \leq \lambda \binom{n}{t} / \binom{k}{t}$, with equality only if $p=0$. 
    
    Of course, $p=0$ implies $E=0$, and $\abs\cT = \lambda \binom{n}{t}/\binom{k}{t}$ further implies $E=U=0$. In other words, every $t$-subset is owned exactly $\lambda$ times by blocks in $\cT$, so we conclude that $\cT$ is a $t$-$(n,k,\lambda)$ design.
\end{proof}

\section*{Acknowledgments}

This research was conducted as part of the Research Experience for Undergraduates and Teachers Program (REU/RET) at California State University, Chico. This material is based upon work supported by the National Science Foundation under Award No. DMS-2244020. 

I would like to thank the Department of Mathematics and Statistics at California State University, Chico, for hosting the program, in particular Dr. Guillermo Alesandroni for his guidance and input on the manuscript, and Dr. John Lind for organizing the research environment. I would also like to thank fellow REU participants Noah Ripke, Phillip Yoon, Abigail Ho, and Patrick Welte for helpful and interesting mathematical discussions. 

\bibliographystyle{amsplain}
\bibliography{references}
\end{document}